\documentclass[11pt,reqno,oneside]{amsart}
\usepackage[T1]{fontenc}
\usepackage{lmodern,amssymb}
\usepackage[a4paper,textwidth=145mm,textheight=234mm,centering,headheight=14pt,headsep=15pt,footskip=20pt]{geometry}
\usepackage{microtype}
\usepackage{xcolor}
\definecolor{crossref}{HTML}{264962}
\definecolor{source}{HTML}{12655F}
\usepackage[bookmarksnumbered=true,colorlinks=true,linkcolor=crossref,citecolor=source,urlcolor=source]{hyperref}
\hypersetup{pdftitle={A Smooth Closing Lemma and a General Density Theorem for Geodesic Flows on Closed Surfaces},
 pdfauthor={Xiaokai Liu, Ra\'ul Ures},pdflang=en,pdfdisplaydoctitle=true}
\newtheorem{main}{Theorem}

\newtheorem{lemma}{Lemma}[section]
\newtheorem{corollary}[lemma]{Corollary}
\newtheorem{proposition}[lemma]{Proposition}
\numberwithin{equation}{section}
\newcommand{\R}{\mathbb R}
\newcommand{\Z}{\mathbb Z}
\newcommand{\Met}{\operatorname{Met}}
\newcommand{\rays}{\mathcal R}
\newcommand{\Prob}{\mathcal U}
\newcommand{\cB}{\mathcal B}
\newcommand{\cV}{\mathcal V}
\newcommand{\cD}{\mathcal D}
\newcommand{\id}{\mathrm{Id}}
\newcommand{\ph}{\varphi}
\newcommand{\Xp}{X_\perp}
\newcommand{\supp}{\operatorname{supp}}
\newcommand{\Area}{\operatorname{Area}}
\newcommand{\WF}{\operatorname{WF}}
\newcommand{\Per}{\operatorname{Per}}
\newcommand{\sgn}{\operatorname{sgn}}
\newcommand{\re}{\operatorname{Re}}

\title[A smooth closing lemma for geodesic flows on closed surfaces]{A Smooth Closing Lemma for Geodesic Flows on Closed Surfaces}
\author{Xiaokai Liu}
\address{Department of Mathematics, Southern University of Science and Technology, Shenzhen, 518055, China}
\email{liuxk2024@mail.sustech.edu.cn}
\author{Ra\'ul Ures}
\address{Department of Mathematics and Shenzhen International Center for Mathematics, Southern University of Science and Technology, Shenzhen, 518055, China}
\email{ures@sustech.edu.cn}
\thanks{Ra\'ul Ures is partially supported by the National Natural Science Foundation of China under Grant No.~W2631008.}
\date{}

\begin{document}

\begin{abstract}
Let $g$ be a smooth Riemannian metric on a closed connected surface. We
show that every $g$-unit tangent vector can be made periodic by an
arbitrarily small smooth change of the metric. More precisely, there are
smooth metrics $g_j\to g$ in $C^\infty$ for which the prescribed
vector is still a unit vector and is periodic for the geodesic flow. This solves the
closing problem for geodesic flows of Riemannian metrics on closed
surfaces.  We also deduce a general density theorem: for a generic smooth
metric and every $L>0$, the periodic vectors of least period greater
than $L$ are dense in the unit tangent bundle.  The key step concerns a fixed
bumpy metric. We prove that every probability
measure on its unit tangent bundle that projects to normalized area and is
invariant under both the geodesic flow and velocity
reversal has full support. Consequently, if a sequence of closed geodesics
is equidistributed on the surface, then its unit tangent vectors, taken in both
orientations, are dense in the unit tangent bundle.
\end{abstract}
\maketitle

\section{Introduction}\label{sec:intro}

Take a unit tangent vector on a closed Riemannian surface and follow the
geodesic it determines. Can one change the metric by an arbitrarily
small amount, in the $C^\infty$ topology, so that this geodesic returns
to its initial position with precisely the same velocity? We prove that this
is always possible. 

Questions of this nature go right back to Poincar\'e.In his study of celestial
mechanics he conjectured that each solution of the equations he
considered can be approximated
by a periodic solution of the same equations \cite{Poincare}. In the form that has become standard, one lets the
equations vary: the \emph{closing problem} asks whether a small
perturbation of a dynamical system can make a prescribed nonwandering
point periodic. For perturbations that are small in the $C^1$ topology
the answer is yes. Pugh proved the $C^1$ closing lemma for
nonwandering points \cite{Pugh1, Pugh}
and deduced the general density theorem \cite{Pugh}: for a
$C^1$-generic vector field on a closed manifold, the nonwandering set is
the closure of the union of the singularities and the periodic orbits.

For perturbations that are small in the $C^r$ topology with $r\ge2$ the
The closing problem is open in general. What is known is that it can fail
when the class of perturbations is restricted. Gutierrez \cite{Gut}
constructed a flow on the punctured torus with a recurrent point that
cannot be made periodic by $C^2$-small perturbations supported near that
point, and Herman \cite{Herman1,Herman2} found Hamiltonians on certain
symplectic tori for which no $C^\infty$-small perturbation of the
Hamiltonian has a periodic orbit on an open set of energy surfaces. On
the other hand, there are several classes of systems for which the
problem has been solved. Gan and Shi \cite{GS} proved a $C^r$ closing
lemma for partially hyperbolic diffeomorphisms with one-dimensional
center, including the volume-preserving case, for every integer $r\ge2$
and for $r=\infty$. In low dimensions, the progress came from symplectic
topology. Building on the work of Irie on Reeb flows recalled below,
Asaoka and Irie \cite{AI} proved a $C^\infty$ closing lemma for
Hamiltonian diffeomorphisms of closed surfaces. For related results see
Qu and Xia \cite{QX}, Cristofaro-Gardiner, Prasad and Zhang \cite{CGPZ},
and Edtmair and Hutchings \cite{EH}.

Geodesic flows have their own closing problem. The geodesic flow of a closed Riemannian manifold preserves a
finite measure of full support, so every unit vector is nonwandering,
and the same question could be asked of each of them. What makes it harder is
that the only allowed perturbations are changes in the metric. Pugh and
Robinson proved a $C^1$ closing lemma for Hamiltonian vector fields
\cite[\S9]{PR}. They explained why their argument does not apply directly to geodesic
flows, and they left the question open \cite[\S10]{PR}. A perturbation
of the metric can be supported in a small ball of the manifold, and so
the change cannot be confined to a
small set of directions.

There is one classic scenario in which nothing needs to be perturbed.
If the metric has negative curvature, or more generally if its geodesic
flow is Anosov, then by the Anosov closing lemma \cite{Anosov67} every
orbit segment which almost closes up is shadowed by a periodic orbit.
Since every unit vector is nonwandering, the periodic vectors of such a
metric are dense in the unit tangent bundle. A prescribed unit vector
then becomes periodic after a pullback of the metric by a diffeomorphism
close to the identity (see Lemma~\ref{lem:move}). The closing problem is
about the metrics that have no such hyperbolicity.

For arbitrary metrics, Rifford \cite{Rifford} proved a closing lemma for perturbations of the
metric that are small in the $C^1$ topology. 
Such a perturbation of the metric is small only in $C^0$
as a perturbation of the geodesic vector field, so this is a closing
lemma in the $C^0$ topology for the dynamics. The counterpart of Pugh's
closing lemma is the statement for perturbations of the metric that are
small in $C^2$, and it's still open.

On surfaces there is another source of closed geodesics. Irie
\cite{Irie} proved that a $C^\infty$-small rescaling of a contact form
on a closed three-manifold can produce a periodic Reeb orbit through any
prescribed nonempty open set. The geodesic flow of a surface is a Reeb
flow, and rescaling the contact form by a function on the surface
amounts to a conformal change of the metric. In this way one obtains,
over any fixed smooth metric $g$, a residual set of smooth functions $f$
on the surface for which the closed geodesics of $e^fg$ have dense union
in the surface \cite{IrieSurvey}.

Chen \cite{Chen} gained control of the directions by enlarging the class
of metrics. He proved the $C^\infty$ closing lemma and the $C^r$
general density theorem for geodesic flows of Finsler metrics on closed
surfaces. Unlike Riemannian metrics, Finsler metrics can be perturbed
near a single unit vector, and when the given metric is Riemannian, the
perturbed metrics in his theorems are Finsler metrics that need not be
Riemannian.

Let us fix the setting. Throughout the paper $M$ is a closed connected
smooth surface, possibly nonorientable, and $r$ is either an integer at
least two or $r=\infty$. We write $\Met^r(M)$ for the space of
Riemannian metrics of class $C^r$ on $M$, with the $C^r$ topology. For a
metric $g$ we denote by $S_gM$ its unit tangent bundle and by $\ph_g^t$
its geodesic flow, parametrized by arclength. Let $z$ be a periodic
vector and $T>0$ one of its periods. The derivative $d_z\ph_g^T$ induces
a linear map on the quotient of $T_zS_gM$ by the direction of the flow,
and we say that the return is \emph{nondegenerate} if this map does not
have the eigenvalue one. A metric is \emph{bumpy} if every periodic
vector is nondegenerate at every positive period, that is, at its least
period and at all the multiples of it. As usual, a subset of a
topological space is \emph{residual} if it contains a countable
intersection of open dense sets, and a property is \emph{generic} if it
holds on a residual set. By the bumpy metric theorem of Abraham
\cite{Abraham} and Anosov \cite{Anosov}, bumpy metrics are generic in
$\Met^r(M)$.

\begin{main}[Closing lemma]\label{thm:closing}
Let $g\in\Met^r(M)$ and $(x,v)\in S_gM$. There exist smooth bumpy
metrics $g_j\to g$ in $C^r$ such that $(x,v)$ is a unit vector for
$g_j$ and is periodic for the geodesic flow of $g_j$, with least
period $T_j$ tending to infinity:
\[
 |v|_{g_j}=1,\qquad \ph_{g_j}^{T_j}(x,v)=(x,v),\qquad T_j\longrightarrow\infty.
\]
\end{main}

Observe that the vector is prescribed in $TM$, length included: the same
tangent vector $v$ has norm one for $g$ and for all the $g_j$. Since the
metrics $g_j$ are bumpy, the closed geodesic through $(x,v)$ is
nondegenerate, and so are its iterates. Finitely many vectors with
distinct base points can be closed at the same time, on geometrically
distinct closed geodesics; this is Corollary~\ref{cor:simultaneous}.

In Theorem~\ref{thm:closing} the metrics $g_j$ depend on the vector that
we want to close. Our second theorem is about all unit vectors at once,
for a single metric.

\begin{main}[General density theorem]\label{thm:density}
For a residual set of $g\in\Met^r(M)$, the metric $g$ is bumpy and,
for every $L>0$, the periodic vectors of least period greater than
$L$ are dense in $S_gM$.
\end{main}

This is the analogue, for geodesic flows on surfaces, of Pugh's general
density theorem. Write $\Per(\ph_g)$ and $\Omega(\ph_g)$ for the sets of
periodic and of nonwandering vectors, respectively. The geodesic flow has no
singularities, and so for the metrics of Theorem~\ref{thm:density} the
conclusion of the general density theorem takes the form
\[
 \overline{\Per(\ph_g)}=\Omega(\ph_g)=S_gM.
\]
For these metrics we also recover the property that Poincar\'e expected.
By continuous dependence on the initial data, every unit-speed geodesic
of such a metric is approximated, in both position and velocity on any
compact interval of time, by closed geodesics of the same metric.

The closed geodesics in our proofs come from an equidistribution
theorem. Li and Staffa \cite{LS} proved that a generic smooth metric on
a closed surface has a sequence of closed geodesics that is
equidistributed with respect to area. See Liu and Liu \cite[Theorem~1.4]{LL} for a different proof.
Such a sequence visits every open subset of the surface,
but this says nothing about the directions in which it does so, and
equidistribution on the surface alone does not control them. On the flat
torus $\R^2/\Z^2$ the horizontal circles at heights $n\beta\bmod 1$,
with $\beta$ irrational, are equidistributed, and yet all their tangent
vectors are horizontal.

Our third theorem is what allows us to control the directions, and it is
the key step of the paper. It deals with the invariant measures of a
fixed metric. Start with a sequence of closed geodesics that is
equidistributed on the surface. Lift each of them to the unit tangent
bundle in its two orientations, and average the
orbital probabilities so obtained with weights proportional to the
lengths. Every weak limit of these averages is a probability measure,
invariant under the geodesic flow and under velocity reversal, whose
projection to the surface is normalized area. Write $\pi:S_gM\to M$ for
the projection, $\iota(x,v)=(x,-v)$ for velocity reversal and
$a_g=dA_g/\Area_g(M)$ for normalized area, and call a measure
\emph{even} if it is invariant under $\iota$.

\begin{main}[Full support]\label{thm:support}
Let $g$ be a smooth bumpy metric on $M$. If a Borel probability
measure $\mu$ on $S_gM$ satisfies
\[
 (\ph_g^t)_*\mu=\mu\quad(t\in\R),\qquad
 \iota_*\mu=\mu,\qquad \pi_*\mu=a_g,
\]
then $\supp\mu=S_gM$.
\end{main}

So for a bumpy metric the directions are under control: if a sequence of
closed geodesics is equidistributed on the surface, then its tangent
vectors, taken in both orientations, are dense in the unit tangent
bundle (Corollary~\ref{cor:mass}). The flat torus shows that this
conclusion can fail without bumpiness. Even without the bumpiness assumption, the proof of Theorem C shows that periodic vectors are dense in the complement of the support of any measure satisfying the three conditions above. On the other hand, if $\mu$ is a weak limit of the symmetrized orbital averages of an equidistributed sequence of closed geodesics, its support is contained in the closure of the periodic vectors. Thus, for any smooth metric admitting such a sequence, the periodic vectors are dense in the entire unit tangent bundle 
(Proposition~\ref{prop:periodic}).

Theorem~\ref{thm:support} should be compared with a recent theorem of
Han \cite[Theorem~1.1]{Han}: on a complete oriented surface of finite
area whose geodesic flow is ergodic, normalized Liouville measure is the
only invariant probability that projects to normalized area. We cannot
assume ergodicity, since the closing lemma concerns arbitrary metrics,
and we do not identify the measure. For closing geodesics it is enough
to know that its support is the whole unit tangent bundle.

Let us describe the proof of Theorem~\ref{thm:support}, assuming that
the surface is oriented. It starts from the construction of Han. A
measure on the circle is the real part of the boundary value of a
holomorphic function on the disk. Doing this in all the fibers of the
unit tangent bundle at once, we obtain from $\mu$ a distribution $W$
whose real part is $\mu$ and whose angular Fourier modes of negative
degree vanish. Flow invariance of $\mu$, together with evenness and
uniform projection, implies that $W$ is invariant under the geodesic
flow, as a short computation with Fourier modes shows. Suppose now that
the support of $\mu$ is not everything, and let $D$ be its complement.
On $D$ the real part of $W$ vanishes, so $W=ih$ with $h$ real. By a
theorem of Bohr, Lefeuvre and Paternain \cite{BLP}, the wavefront set of
an invariant distribution such as $W$ lies in an open half-space,
whereas the wavefront set of a real distribution is symmetric. Hence $h$
has no wavefront set at all on $D$, which means that it is a smooth
first integral of the geodesic flow there. An explicit formula for $h$
in terms of the conditional measures of $\mu$ on the fibers shows, in
addition, that its derivative along the fibers never vanishes. All this
is done in Section~\ref{sec:integral}.

In Section~\ref{sec:full} we use $h$ to produce periodic orbits in $D$
without changing the metric. Take a vector in $D$ whose orbit comes back
close to it. Since $h$ is invariant, the endpoint lies on the same level
of $h$ as the initial vector, and so the two differ only by a
displacement along the flow and by a displacement transverse to the flow
inside the level. When we rotate the initial vector in its fiber, a
shear in the linearized flow moves the transverse displacement at a
definite rate, and we can make it vanish. The displacement along the
flow is then absorbed by a change of the return time. The periodic orbit
that we obtain lies on a level of the first integral $h$, hence its
return has the eigenvalue one, and this is impossible for a bumpy
metric.

Section~\ref{sec:closing} contains the proofs of
Theorems~\ref{thm:closing} and~\ref{thm:density}. Given a metric and a
unit vector, we approximate the metric by smooth bumpy metrics that have
a sequence of closed geodesics equidistributed on the surface, and we
apply Theorem~\ref{thm:support} to the weak limits of the averages
described above. This gives periodic vectors as close as we wish to the
prescribed one. A bumpy metric has only finitely many periodic orbits of
bounded period, so these periodic vectors can be chosen with large least
period, and a pullback by a diffeomorphism close to the identity moves
them to the prescribed vector. Theorem~\ref{thm:density} then follows
from the persistence of nondegenerate periodic orbits and a Baire
category argument.

Further results in this direction, among them the hyperbolicity of the
closed geodesics obtained by closing, versions of
Theorems~\ref{thm:closing} and~\ref{thm:density} inside a fixed
conformal class, and the equidistribution of closed geodesics in the
unit tangent bundle, will appear in a companion paper.

\section*{Acknowledgments}

We are grateful to Federico Rodriguez Hertz for his useful
comments, and for the suggestion that was the starting point of this
work, which is described in the section on the use of AI.

\section{Invariant distributions and uniform projection}\label{sec:integral}

Throughout this section $M$ is oriented and $g$ is a smooth metric,
which need not be bumpy. We write $SM=S_gM$ and $\ph^t=\ph_g^t$. Let $X$
be the vector field generating the geodesic flow, let $V$ be the one
generating the positive rotation $\rho_\theta$ in the fibers, and set
$\Xp=[X,V]$. We fix once and for all an even invariant probability $\mu$
with $\pi_*\mu=a_g$, and we consider the complement of its support,
\[
 D=SM\setminus\supp\mu.
\]
This is an open set, invariant under $\ph^t$ for all $t\in\R$. It may
well be empty, and Theorem~\ref{thm:support} says that it is empty when
$g$ is bumpy. In this section we show that $D$ carries a smooth first
integral of the geodesic flow whose derivative in the direction of the
fibers never vanishes.

We begin by recalling the structure of the unit tangent bundle. The
contact form on $SM$ is $\alpha_{(x,v)}(\xi)=g_x(v,d\pi\,\xi)$. Using
the Levi-Civita connection, a tangent vector to $SM$ at $(x,v)$ is
represented by a pair $(w,\zeta)$, in which $w$ is the velocity of the
base point and $\zeta\perp v$ is the covariant derivative of the unit
vector as it moves. If $J$ denotes the rotation by $\pi/2$ in the
positive sense in each tangent plane, then in this splitting
\[
 X=(v,0),\qquad V=(0,Jv),\qquad
 \Xp=(-Jv,0),\qquad [V,\Xp]=X.
\]
The bracket identities can be checked in normal coordinates at $x$,
where they reduce to a differentiation in the angular variable. In the
same coordinates one finds
\[
 d\alpha\big((w,\zeta),(w',\zeta')\big)=g_x(\zeta,w')-g_x(\zeta',w).
\]
Hence $\alpha(X)=1$, $\iota_Xd\alpha=0$ and $d\alpha(\Xp,V)=1$. The
geodesic flow preserves $\alpha$, hence also the Liouville probability
$m$, which is the volume density of $\alpha\wedge d\alpha$ normalized to
have total mass one. In a local oriented orthonormal frame,
\[
 dm=da_g(x)\,\frac{d\theta}{2\pi}.
\]
In particular $m$ has full support. Since $X$ and $V$ both preserve $m$,
so does their bracket $\Xp$.

Next we set up Fourier analysis in the fibers. For us, distributions on
$SM$ are the continuous linear functionals on $C^\infty(SM)$, and a
function $u$ is identified with the functional $F\mapsto\langle
u,F\rangle=\int_{SM}uF\,dm$. Note that this pairing is complex bilinear,
with no conjugation. For $k\in\Z$, the $k$-th Fourier mode of a function
$F$ is
\[
 P_k F(z)=\frac1{2\pi}\int_0^{2\pi} F(\rho_\theta z)e^{-ik\theta}\,d\theta.
\]
For a distribution $u$ we define $u_k=P_ku$ by duality, that is, by
$\langle u_k,F\rangle=\langle u,P_{-k}F\rangle$. With these conventions
$Vu_k=iku_k$, and $u=\sum_{k\in\Z}u_k$ in $\cD'(SM)$, because the modes
of a smooth test function decay rapidly in every fixed $C^\infty$
seminorm. We say that $u$ is \emph{fiberwise holomorphic} if $u_k=0$ for
all $k<0$, and we write $Su=\sum_{k\ge0}u_k$ for the projection of $u$
onto the modes of nonnegative degree.

The geodesic vector field does not preserve the degrees, but it only
mixes neighboring ones. To see this, put $\eta_\pm=\tfrac12(X\pm i\Xp)$,
so that $X=\eta_++\eta_-$. Since $[V,\eta_\pm]=\pm i\eta_\pm$, the
operator $\eta_+$ raises the angular degree by one and $\eta_-$ lowers
it by one. Let us compare $XSu$ with $SXu$. Applying $X$ to
$Su=\sum_{k\ge0}u_k$ gives
\[
 XSu=\sum_{k\ge0}\eta_+u_k+\sum_{k\ge0}\eta_-u_k .
\]
On the other hand $Xu=\sum_{k\in\Z}(\eta_+u_k+\eta_-u_k)$, where
$\eta_+u_k$ has degree $k+1$ and $\eta_-u_k$ has degree $k-1$. The
projection $S$ keeps the first when $k\ge-1$ and the second when
$k\ge1$, and so
\[
 SXu=\sum_{k\ge-1}\eta_+u_k+\sum_{k\ge1}\eta_-u_k .
\]
Subtracting, the sums in $\eta_+$ differ only by the term with $k=-1$,
and the sums in $\eta_-$ only by the term with $k=0$. This is the
commutator formula of Bohr, Lefeuvre and Paternain
\cite[Eq.~(2.8)]{BLP},
\begin{equation}\label{eq:commutator}
 [S,X]u=\eta_+u_{-1}-\eta_-u_0.
\end{equation}
They state it for functions, and the computation we have just made shows
that it holds for every distribution $u$.

\begin{lemma}\label{lem:holomorphic}
Let $u$ be the distribution $\langle u,F\rangle=\int F\,d\mu$.
Then $W=2Su-1$ is fiberwise holomorphic, $\re W=u$ and $XW=0$.
On $D$ we have $W=ih$ for a real function $h\in C^\infty(D)$
satisfying $Xh=0$.
\end{lemma}

\begin{proof}
The construction is that of Han \cite[Section~2]{Han}, and it uses the
three properties of $\mu$ one after the other. First, uniform projection
determines the mode of degree zero. The fiber average $P_0F$ of a test
function is a function on the base, and $\mu$ and $m$ have the same
projection, so
\[
 \langle u_0,F\rangle=\int P_0F\,d\mu=\int P_0F\,dm=\int F\,dm.
\]
Hence $u_0=1$. Second, evenness kills the odd modes. Indeed, velocity
reversal is the rotation by $\pi$ in each fiber, which multiplies the
modes of degree $k$ by $(-1)^k$, and therefore $u_k=0$ for every odd
$k$. Finally $u$ is real, and this means that $u_{-k}=\overline{u_k}$.
Putting these three facts together we get
\[
 W=1+2\sum_{k\ge1}u_k,\qquad \re W=u.
\]
Thus $W$ is fiberwise holomorphic and its real part is $u$. Let us see
that it is invariant. Since $\mu$ is invariant under the flow, $Xu=0$.
Moreover both terms on the right-hand side of \eqref{eq:commutator}
vanish, the first because $u_{-1}=0$ and the second because $u_0$ is
constant. Hence $XW=2SXu-2[S,X]u=0$.

We now turn to the regularity of $W$ on $D$, which is the main point.
The input is a theorem of Bohr, Lefeuvre and Paternain
\cite[Corollary~4.3, Eqs.~(4.7)--(4.8)]{BLP}: if a distribution is
invariant under the geodesic flow and its angular degrees are bounded
below, then its wavefront set lies in a strict half-space. For $W$ this
gives
\[
 \WF(W)\subset\{(z,\xi)\in T^*SM\setminus 0:\xi(V_z)>0\}.
\]
On the other hand $\re W=u$ vanishes on $D$, which says that $\overline
W=-W$ there. Complex conjugation replaces each covector of the wavefront
set by its opposite, whereas multiplication by $-1$ does not change the
wavefront set. So $\WF(W|_D)$ is symmetric under
$(z,\xi)\mapsto(z,-\xi)$, and in view of the strict inequality above
this is possible only if $\WF(W|_D)=\varnothing$. In other words, $W$ is
smooth on $D$. Thus $h=-iW|_D$ is a smooth real function, defined on all
of $D$ at once, and $Xh=0$.
\end{proof}

The next lemma gives the sign of the derivative of $h$ along the fibers.
This is the property on which everything in Section~\ref{sec:full}
rests.

\begin{lemma}\label{lem:angular}
On $D$ the first integral of Lemma~\ref{lem:holomorphic} satisfies
$Vh\le-(1+h^2)$. In particular $Vh\le-1$.
\end{lemma}

\begin{proof}
The idea is to compute $h$ fiber by fiber, in terms of the conditional
measures of $\mu$. Disintegrate $\mu$ over $a_g$, and write $\mu_x$ for
the conditional probability on $S_xM$. Velocity reversal preserves each
fiber and $\mu$ is even, so by the uniqueness of the disintegration
$\mu_x$ is invariant under the rotation by $\pi$ for almost every $x$.
We work in a local oriented orthonormal frame, in which a unit vector is
described by its base point $x$ and its angle $\theta$, and we take a
product $B\times I\subset D$, where $B$ is an open disk in $M$ and $I$
is an open arc of the circle of angles. Since $\mu(B\times I)=0$, we
have $\mu_x(I)=0$ for almost every $x\in B$.

To compute $W$ on $B\times I$ we sum its Fourier series by Abel's
method. For $0<s<1$ set
\[
 W_s=1+2\sum_{k\ge1}s^k u_k,\qquad
 K_s(t)=1+2\sum_{k\ge1}s^k e^{ikt}=\frac{1+se^{it}}{1-se^{it}}.
\]
By the rapid decay of the modes of test functions, $W_s\to W$ in the
sense of distributions as $s\uparrow1$. Let us identify $W_s$ over $B$.
Let $F$ be a test function supported over $B$. Changing the angular
variable to $\theta=\phi+t$ in the formula for $P_{-k}F(x,\phi)$, we
find
\[
 \langle u_k,F\rangle=\int P_{-k}F\,d\mu
 =\int F(x,\theta)\left(\int e^{ik(\theta-\phi)}\,d\mu_x(\phi)\right)
      dm(x,\theta).
\]
Thus, over $B$, the mode $u_k$ is the bounded function given by the
inner integral. Summing the series we obtain, for almost every $x\in B$
and every angle $\theta$,
\[
 W_s(x,\theta)=\int K_s(\theta-\phi)\,d\mu_x(\phi).
\]
For fixed $s<1$ the series and the series of its angular derivatives
converge absolutely and uniformly in $\theta$, because
$\sum_{k\ge1}ks^k<\infty$. We may therefore differentiate term by term
as well.

Now we let $s\uparrow1$, staying away from the support of $\mu$. Choose
an open arc $I_0$ with $\overline{I_0}\subset I$. For $\theta\in I_0$
and $\phi\notin I$, the denominator of $K_s(\theta-\phi)$ stays
uniformly away from zero as $s\uparrow1$, and on this set the kernel and
its first angular derivative converge uniformly to
$i\cot((\theta-\phi)/2)$ and to its derivative. We test $W_s$ and $VW_s$
against functions supported in $B\times I_0$. By dominated convergence
the limits are given by the limiting kernels, and on the other hand they
are $ih$ and $iVh$. Hence, almost everywhere on $B\times I_0$,
\begin{equation}\label{eq:kernel}
 \begin{aligned}
 h(x,\theta)&=\int\cot\left(\frac{\theta-\phi}{2}\right)\,d\mu_x(\phi),\\
 Vh(x,\theta)&=-\frac12\int\csc^2\left(\frac{\theta-\phi}{2}\right)\,d\mu_x(\phi).
 \end{aligned}
\end{equation}

So far we have not used the symmetry of $\mu_x$. Since $\mu_x$ is
antipodally symmetric, $\mu_x(I+\pi)=0$ as well. Thus, for $\theta\in
I_0$, both poles of $\cot(\theta-\phi)$ stay uniformly away from the
support of $\mu_x$, for almost every $x\in B$. We now average each of
the two formulas in \eqref{eq:kernel} over the angles $\phi$ and
$\phi+\pi$. By the elementary identities
\[
 \tfrac12\big(\cot\tfrac t2-\tan\tfrac t2\big)=\cot t,\qquad
 \tfrac14\big(\csc^2\tfrac t2+\sec^2\tfrac t2\big)=\csc^2t,
\]
we obtain, almost everywhere on $B\times I_0$,
\[
 h(x,\theta)=\int\cot(\theta-\phi)\,d\mu_x(\phi),\qquad
 Vh(x,\theta)=-\int\csc^2(\theta-\phi)\,d\mu_x(\phi).
\]
Write $q(\phi)=\cot(\theta-\phi)$. Since $\csc^2=1+\cot^2$, the two
formulas say that $h=\int q\,d\mu_x$ and $-Vh=\int(1+q^2)\,d\mu_x$.
Hence, by Cauchy-Schwarz,
\[
 -Vh-1-h^2=\int q^2\,d\mu_x-\Big(\int q\,d\mu_x\Big)^2\ge0
\]
almost everywhere on $B\times I_0$. By
Lemma~\ref{lem:holomorphic} the functions $h$ and $Vh$ are continuous,
and no regularity of $x\mapsto\mu_x$ is needed. As $m$ gives positive
mass to every nonempty open subset of the product, the inequality holds
everywhere on $B\times I_0$. Products of this form cover $D$, and the
lemma follows.
\end{proof}

The flat torus of the introduction is a good example to keep in mind.
For the horizontal circles the symmetrized averages converge weakly to
the product of normalized area and $\tfrac12(\delta_0+\delta_\pi)$, so
$D$ consists of the vectors that are not horizontal. There
formula~\eqref{eq:kernel} gives
\[
 h(\theta)=\tfrac12\big(\cot(\theta/2)-\tan(\theta/2)\big)=\cot\theta,
 \qquad Vh=-\csc^2\theta
\]
away from the two horizontal directions. The levels of $h$ are made of
the invariant tori on which the direction is constant. The two antipodal
atoms give the same value of $\cot(\theta-\phi)$, so the variance in the
proof of Lemma~\ref{lem:angular} vanishes and $Vh=-(1+h^2)$. The
inequality of the lemma is an equality in this case.

\section{Full support for bumpy metrics}\label{sec:full}

We keep the notation of Section~\ref{sec:integral} and assume that $D$
is not empty. Our aim is to find a periodic vector in $D$, and the first
integral $h$ tells us where to look. By Lemma~\ref{lem:angular} we have
$Vh<0$, so within each fiber a vector of $D$ is locally determined by
the value of $h$. Suppose that the orbit of some vector comes back close
to it. The values of $h$ at the two ends of the orbit segment are the
same. So the initial vector and the endpoint differ only in two
directions: the direction of the flow, and one direction transverse to
it inside the level of $h$. We shall remove the transverse component by
rotating the initial vector in its fiber, and the component along the
flow by changing the return time.

To carry this out we use a frame adapted to $h$. Set
\[
 r_0=Vh,\qquad Y=r_0\Xp-(\Xp h)V,\qquad Z=\frac{V}{r_0}.
\]
Then $Y$ and $Z$ span $\ker\alpha$, and $Yh=0$, $Zh=1$. Thus $Y$ is
tangent to the levels of $h$, while $Z$ is vertical and crosses the
levels at unit speed. We write $\ph_Y^b$ and $\ph_Z^c$ for the local
flows of $Y$ and $Z$. They are defined only for small times, which is
all that we shall need. Only the geodesic flow $\ph^t$ has to be defined
on $D$ for all time, and it is, because $D$ is invariant.

The first lemma describes the linearized flow in this frame. The field
$Y$ is carried along by the flow, and $Z$ is sheared in the direction of
$Y$ at a rate that never vanishes.

\begin{lemma}\label{lem:shear}
The geodesic flow preserves $Y$. For $z\in D$ and $w=\ph^t z$,
\begin{equation}\label{eq:shear}
 d_z\ph^t Z_z=Z_w-C_t(z)Y_w,\qquad
 C_t(z)=\int_0^t\frac{ds}{r_0(\ph^s z)^2}.
\end{equation}
In particular, if $\ph^Tz=z$ for some $T>0$, the transverse return
in the basis $(Y_z,Z_z)$ is a nonidentity unipotent matrix.
\end{lemma}

\begin{proof}
We first characterize $Y$ by two equations. The identities $Xh=0$ and
$d\alpha(\Xp,V)=1$ give
\[
 \alpha(Y)=0,\qquad \iota_Yd\alpha=dh.
\]
To check the second one, evaluate $\iota_Yd\alpha$ on $X$, $\Xp$ and
$V$. The results are $0$, $\Xp h$ and $r_0$, which are the values of
$dh$ on these three fields. Since $d\alpha$ is nondegenerate on
$\ker\alpha$, the two equations determine $Y$ uniquely. Now the geodesic
flow preserves $\alpha$ and $h$, so it preserves $Y$ as well. In
particular $[X,Y]=0$.

The field $Z$ is not preserved, and we compute how it changes. From
$Xh=0$ we get $Xr_0=[X,V]h=\Xp h$, and hence
\[
 [X,Z]=\frac{\Xp}{r_0}-\frac{Xr_0}{r_0^2}V=\frac{Y}{r_0^2}.
\]
Therefore the pullback of $Z$ under the flow satisfies
\[
 \frac{d}{dt}(\ph^t)^*Z=(\ph^t)^*[X,Z]
     =\frac{Y}{(r_0\circ\ph^t)^2}.
\]
Here we have used once more that $Y$ is invariant. Integrating from $0$
to $t$ at the point $z$, we obtain $(d_z\ph^t)^{-1}Z_w=Z_z+C_t(z)Y_z$.
It remains to apply $d_z\ph^t$ and to use $d_z\ph^tY_z=Y_w$, and
\eqref{eq:shear} follows.

For the last assertion, recall that the contact plane $\ker\alpha$ is
invariant under the flow and complementary to its direction. At a
periodic vector it therefore represents the quotient of the tangent
space by the flow direction, and by \eqref{eq:shear} the transverse
return has, in the basis $(Y_z,Z_z)$, the matrix
\[
 \begin{pmatrix}1&-C_T(z)\\0&1\end{pmatrix}.
\]
This is not the identity, because $C_T(z)$ is the integral of a positive
function and so is strictly positive when $T>0$.
\end{proof}

We can now close orbits in $D$. Recall that a vector $z$ is
\emph{recurrent} if $\ph^{t_n}z\to z$ for some sequence of times
$t_n\to\infty$.

\begin{lemma}\label{lem:recurrent}
Every recurrent vector $z\in D$ is a limit of periodic vectors in $D$
based at $\pi(z)$.
\end{lemma}

\begin{proof}
We first choose coordinates near $z$ adapted to the frame $X,Y,Z$. Since
these three fields are linearly independent at every point, the map
\[
 \Psi(a,b,c)=\ph^a\ph_Y^b\ph_Z^c z
\]
is a diffeomorphism from a small open cube centered at the origin onto a
neighborhood of $z$ in $D$. In the coordinates $(a,b,c)$ we have
$X=\partial_a$ and also $Y=\partial_b$, the latter because $\ph^a$
preserves $Y$. The curve $z(c)=\Psi(0,0,c)$ is the orbit of $z$ under
the flow of $Z$. As $Z$ is vertical, this curve stays in the fiber of
$z$, that is, $\pi(z(c))=\pi(z)$. Moreover, the relations $Xh=Yh=0$ and
$Zh=1$ give
\[
 h(\Psi(a,b,c))=h(z)+c,\qquad Z=A\partial_a+B\partial_b+\partial_c.
\]
Here $A$ and $B$ are smooth functions on the cube. The first formula
says that the third coordinate is $h$, up to an additive constant. The
functions $A$ and $B$ vanish along the curve $z(c)$, that is, $A(0,0,c)=B(0,0,c)=0$,
because $z'(c)=Z_{z(c)}$. The function $A$ can be computed, and for this we determine
$\Psi^*\alpha$. We first need to know how the flow of $Y$ acts on
$\alpha$. By Cartan's formula,
$L_Y\alpha=d(\alpha(Y))+\iota_Yd\alpha$. The first term vanishes because
$\alpha(Y)=0$, and the second one is $dh$, as we saw in the proof of
Lemma~\ref{lem:shear}. Hence $L_Y\alpha=dh$. Since $Yh=0$, the function
$h$ is invariant under the flow of $Y$, and therefore
\[
 \frac{d}{db}(\ph_Y^b)^*\alpha=(\ph_Y^b)^*L_Y\alpha
 =d(h\circ\ph_Y^b)=dh .
\]
The right-hand side does not depend on $b$, so integrating from $0$ to
$b$ we get $(\ph_Y^b)^*\alpha=\alpha+b\,dh$.

We now evaluate $\Psi^*\alpha$ on the three coordinate fields. The
differential of $\Psi$ sends $\partial_a$ to $X$, and $\alpha(X)=1$. It
sends $\partial_b$ to the image of $Y$ under $\ph^a$, which is $Y$
again, and $\alpha(Y)=0$. Finally, write $p=\ph_Z^cz$. The differential
of $\Psi$ sends $\partial_c$ to the image of $Z_p$ under
$\ph^a\circ\ph_Y^b$. The geodesic flow preserves $\alpha$, so
\[
 (\Psi^*\alpha)(\partial_c)
 =\big((\ph_Y^b)^*\alpha\big)(Z_p)
 =\alpha(Z_p)+b\,dh(Z_p)=b ,
\]
because $\alpha(Z)=0$ and $Zh=1$. The three values are $1$, $0$ and $b$,
that is,
\[
 \Psi^*\alpha=da+b\,dc.
\]
Applying this to $Z=A\partial_a+B\partial_b+\partial_c$, and using
$\alpha(Z)=0$ once more, we get $A=-b$.

Next we fix the constants. Since $z$ is recurrent, there are times
$t_n\to\infty$, with $t_n\ge1$, such that $\ph^{t_n}z\to z$. Fix a
number $\kappa$ with $0<\kappa<C_1(z)$. By continuity there is a closed
cube $Q=[-\varepsilon,\varepsilon]^3$ contained in the domain of the
coordinates such that
\begin{equation}\label{eq:cubeQ}
 C_1(z(c))\ge\kappa\quad (|c|\le\varepsilon),\qquad
 |B|<\kappa/2\quad\text{on }Q.
\end{equation}
For $n$ large, the endpoint $\ph^{t_n}z$ lies in
$\Psi(\operatorname{int}Q)$.

We now keep the time $t_n$ fixed and move the initial vector along the
curve $z(c)$, starting from $c=0$, for as long as the endpoint
$\ph^{t_n}z(c)$ remains in $\Psi(Q)$. In between, the orbit segment may
well leave the chart. This does not matter, since it stays in $D$, where
\eqref{eq:shear} is valid for all times. As $h$ is invariant and the
third coordinate is $h-h(z)$, the endpoint has the same third coordinate
as $z(c)$, and we can write
\[
 \ph^{t_n}z(c)=\Psi(a_n(c),b_n(c),c),\qquad
 (a_n(0),b_n(0))\longrightarrow(0,0).
\]
The derivative of the endpoint with respect to $c$ is $d_{z(c)}\ph^{t_n}
Z_{z(c)}$, which is given by \eqref{eq:shear}. In coordinates this reads
\begin{equation}\label{eq:variations}
 \begin{aligned}
 a'_n(c)&=A(a_n(c),b_n(c),c)=-b_n(c),\\
 b'_n(c)&=B(a_n(c),b_n(c),c)-C_{t_n}(z(c))\le-\kappa/2.
 \end{aligned}
\end{equation}
The inequality is where \ref{eq:cubeQ} enters. Since $t_n\ge1$ and the
integrand in $C_t$ is positive, we have $C_{t_n}(z(c))\ge
C_1(z(c))\ge\kappa$, while $|B|<\kappa/2$. Notice that this bound is
uniform in $n$, and that it requires no upper bound on $C_{t_n}(z(c))$,
which may be very large.

Thus $b_n$ decreases at a definite rate, and we use this to bring it to
zero. If $b_n(0)=0$ there is nothing to do, and we take $c_n=0$.
Otherwise put
\[
 \sigma_n=\sgn b_n(0),\qquad s_n=\frac{2|b_n(0)|}{\kappa}.
\]
Since $a_n(0)$ and $b_n(0)$ tend to zero, for all sufficiently large $n$
we have
\[
 \max\big\{|a_n(0)|+|b_n(0)|^2/\kappa,\ |b_n(0)|,\ s_n\big\}<\varepsilon.
\]
We move $c=\sigma_ns$ from $s=0$, in the direction in which $|b_n|$
decreases, and we stop at the first zero of $b_n(c)$, or when the
endpoint first touches $\Psi(\partial Q)$, or at $s=s_n$, whichever
comes first. Before the first zero, $b_n(\sigma_ns)$ has the sign
$\sigma_n$. So, whatever the sign of $b_n(0)$, \eqref{eq:variations}
gives
\[
 \frac{d}{ds}|b_n(\sigma_ns)|
   =\sigma_n^2 b'_n(\sigma_ns)=b'_n(\sigma_ns)\le-\kappa/2.
\]
Integrating up to the stopping time, and using continuity at that time,
we get $|b_n(c)|\le|b_n(0)|-\kappa s/2$. The first equation in
\eqref{eq:variations} then controls $a_n$. Indeed, before the first
zero,
\[
 \frac{d}{ds}a_n(\sigma_ns)=-\sigma_nb_n(\sigma_ns)=-|b_n(\sigma_ns)|,
\]
and $\int_0^{s_n}\big(|b_n(0)|-\kappa s/2\big)\,ds=|b_n(0)|^2/\kappa$,
so $a_n$ moves by at most $|b_n(0)|^2/\kappa$ up to the stopping time.
Altogether,
\[
 |b_n(c)|\le |b_n(0)|-\kappa s/2,\qquad
 |a_n(c)|\le |a_n(0)|+|b_n(0)|^2/\kappa,\qquad |c|\le s_n.
\]
By the choice of $n$, the three right-hand sides are less than
$\varepsilon$. So the three coordinates of the endpoint stay strictly
inside $Q$, and the endpoint cannot have reached the boundary. On the
other hand, the first inequality forces $b_n$ to vanish at some $s\le
s_n$. We have thus found $c_n$ with $|c_n|\le s_n$ and $b_n(c_n)=0$.

In either case $c_n\to0$ and $a_n(c_n)\to0$. At this value of the
parameter,
\[
 \ph^{t_n}z(c_n)=\Psi(a_n(c_n),0,c_n)=\ph^{a_n(c_n)}z(c_n).
\]
Applying $\ph^{-a_n(c_n)}$ to both sides gives
$\ph^{t_n-a_n(c_n)}z(c_n)=z(c_n)$. Since $t_n\to\infty$ and
$a_n(c_n)\to0$, this is a positive period of $z(c_n)$, not necessarily
the least one, for all sufficiently large $n$. These periodic vectors
belong to $D$ and are based at $\pi(z)$, and they converge to $z$.
\end{proof}

\begin{proof}[Proof of Theorem~\ref{thm:support}]
Suppose first that $M$ is oriented, and assume, arguing by
contradiction, that $D$ is not empty. Then $D$ is an open set with
$m(D)>0$, although $\mu(D)=0$. By the Poincar\'e recurrence theorem,
applied to the time-one map of the flow and to the invariant measure
$m$, almost every vector of $D$ is recurrent, and
Lemma~\ref{lem:recurrent} then provides a periodic vector in $D$. By
Lemma~\ref{lem:shear} its transverse return has the eigenvalue one. This
is impossible, because $g$ is bumpy.

Let us remark that the degeneracy of a periodic orbit in $D$ can be seen
without the shear formula. Indeed, if $\ph^Tq=q$ with $q\in D$, the
covector $dh_q$ vanishes on $X_q$, does not vanish on $V_q$, and
satisfies $dh_q\circ d_q\ph^T=dh_q$ because $h$ is invariant. It
therefore induces, on the quotient by the flow direction, a nonzero
covector fixed by the transverse return. What \eqref{eq:shear} is really
needed for is the existence of the periodic orbit, in
Lemma~\ref{lem:recurrent}.

Suppose now that $M$ is nonorientable. Let $p:\widetilde M\to M$ be the
orientation double cover, and let $\hat p:S_{p^*g}\widetilde M\to S_gM$
be the map induced by $p$ on unit vectors. We reduce to the oriented
case, and for this we have to check two things. The first is that $p^*g$
is bumpy. The geodesic flow of $p^*g$ projects under $\hat p$ to that of
$g$. So if a vector upstairs is periodic with period $T$, its image is
periodic with the same period $T$, and the differential of $\hat p$
conjugates the two transverse returns at time $T$. Downstairs $T$ may be
a multiple of the least period, but bumpiness of $g$ covers all the
multiples. Hence the return upstairs is nondegenerate.

The second is that $\mu$ lifts to a measure of the same kind. We lift
$\mu$ by giving equal weights to the two preimages of each vector,
\[
 \int F\,d\widetilde\mu=\frac12\int_{S_gM}
                  \sum_{\hat p\tilde z=z}F(\tilde z)\,d\mu(z).
\]
The flow and the velocity reversal map the pair of preimages of a vector
bijectively onto the pair of preimages of its image, and therefore
$\widetilde\mu$ is invariant and even. Its projection to $\widetilde M$
is the normalized area of $p^*g$, because $p$ is a local isometry and
the total area is doubled. By the oriented case, the support of
$\widetilde\mu$ is all of $S_{p^*g}\widetilde M$. Since $\mu$ is the
image of $\widetilde\mu$ under $\hat p$, the support of $\mu$ is all of
$S_gM$.
\end{proof}

\section{The closing lemma and the general density theorem}\label{sec:closing}

We now return to an arbitrary closed surface $M$, orientable or not, and
prove Theorems~\ref{thm:closing} and~\ref{thm:density}. We proceed in
three stages. First we combine Theorem~\ref{thm:support} with the
equidistribution theorem of Li and Staffa, and obtain metrics whose
periodic vectors are dense. Then we collect some facts about bumpy
metrics. Finally we move periodic vectors to prescribed positions by
diffeomorphisms.

For a smooth metric $g$ on $M$ we denote by $\Prob(g)$ the set of Borel
probabilities on $S_gM$ that are even, invariant under the geodesic
flow, and project to $a_g$. These are the measures considered in
Theorem~\ref{thm:support}. The Liouville probability is one of them, and
$\Prob(g)$ is compact in the weak topology, because each of the three
conditions is closed under weak convergence and $S_gM$ is compact.

Closed geodesics produce measures of this kind in the limit. Let
$\gamma$ be a nonconstant closed geodesic parametrized by arclength, and
let $\ell(\gamma)$ be its length, counted with multiplicity if $\gamma$
is traversed several times. Its \emph{symmetrized orbital probability}
is
\[
 \nu_\gamma(F)=\frac{1}{2\ell(\gamma)}
   \int_0^{\ell(\gamma)}
    \big(F(\gamma(t),\dot\gamma(t))+F(\gamma(t),-\dot\gamma(t))\big)\,dt .
\]
It is even by construction, and it is invariant under the flow because
$\iota\ph_g^t=\ph_g^{-t}\iota$. For a sequence $(\gamma_i)$ of such
geodesics we consider the averages weighted by length,
\[
 \Lambda_N=\frac{\sum_{i=1}^N\ell(\gamma_i)\nu_{\gamma_i}}
                  {\sum_{i=1}^N\ell(\gamma_i)}.
\]
We say that $(\gamma_i)$ is \emph{equidistributed on the base} if
$\pi_*\Lambda_N\rightharpoonup a_g$. Here and below, weak convergence is
tested against continuous functions.

\begin{corollary}\label{cor:mass}
Let $g$ be smooth and bumpy. For every sequence of closed geodesics
equidistributed on the base and every nonempty open set $O\subset S_gM$,
\begin{equation}\label{eq:mass}
 \liminf_{N\to\infty}\Lambda_N(O)
     \ge\min_{\mu\in\Prob(g)}\mu(O)>0.
\end{equation}
In particular, the unit tangent vectors to the geodesics in this
sequence, taken in both orientations, are dense in $S_gM$.
\end{corollary}

\begin{proof}
Every weak accumulation point of the sequence $\Lambda_N$ belongs to
$\Prob(g)$. Indeed, it is even and invariant because each $\Lambda_N$
is, and it projects to $a_g$ because the projections converge. Since $O$
is open, the function $\mu\mapsto\mu(O)$ is lower semicontinuous for the
weak topology. It therefore attains its minimum on the compact set
$\Prob(g)$, and the minimum is positive, since by
Theorem~\ref{thm:support} the minimizing measure gives positive mass to
$O$.

To prove \eqref{eq:mass}, choose a subsequence along which
$\Lambda_N(O)$ converges to its lower limit, and then a further
subsequence that converges weakly to some $\mu\in\Prob(g)$. By lower
semicontinuity, $\liminf_{N\to\infty}\Lambda_N(O)\ge\mu(O)$, and
\eqref{eq:mass} follows. In particular $\Lambda_N(O)>0$ for $N$ large,
which means that some geodesic of the sequence, with one of its two
orientations, has a tangent vector in $O$.
\end{proof}

Bumpiness enters Corollary~\ref{cor:mass} through
Theorem~\ref{thm:support}, and without it the conclusion can fail: for
the horizontal circles on the flat torus, the tangent vectors of the
given sequence point in two directions only. If we ask only for the
density of all periodic vectors, however, no such assumption is needed.

\begin{proposition}\label{prop:periodic}
Let $g$ be a smooth metric on $M$ with a sequence of closed geodesics
equidistributed on the base. Then the periodic vectors are dense in
$S_gM$.
\end{proposition}

\begin{proof}
By compactness, the averages $\Lambda_N$ of the given sequence have a
weak accumulation point. We fix one and call it $\mu$. As in the proof
of Corollary~\ref{cor:mass}, $\mu\in\Prob(g)$. Let
$E=\overline{\Per(\ph_g)}$. Each $\Lambda_N$ is carried by periodic
orbits, so $\Lambda_N(E)=1$, and since $E$ is closed it follows that
$\mu(E)=1$. Thus $\supp\mu\subset E$. It remains to show that the
complement $D$ of the support is contained in $E$ as well, and there is
nothing to prove if $D$ is empty. Suppose first that $M$ is oriented. As
in the proof of Theorem~\ref{thm:support}, almost every vector of the
open set $D$ is recurrent with respect to Liouville measure, and so the
recurrent vectors are dense in $D$. By Lemma~\ref{lem:recurrent}, which
does not require bumpiness, each of them is a limit of periodic vectors.
Hence $D\subset E$.

If $M$ is nonorientable, we pass to the orientation double cover as in
the proof of Theorem~\ref{thm:support}. The lift $\widetilde\mu$ of
$\mu$ with equal weights is even and invariant, and it projects to
normalized area. Over an evenly covered open set each of the two sheets
receives half of the mass, and therefore $\supp\widetilde\mu=\hat
p^{-1}(\supp\mu)$. The argument above, applied upstairs, shows that the
periodic vectors of the lifted flow are dense in the complement of this
set. Their images under $\hat p$ are periodic vectors, and they are
dense in $D$. So $D\subset E$ in this case too.
\end{proof}

A generic smooth metric has a sequence of closed geodesics
equidistributed on the base. By the theorem of Li and Staffa
\cite{LS}, there is a residual set of
$g\in\Met^\infty(M)$ for which one can find a sequence $(\gamma_i)$ of
closed geodesics of $g$ such that, for every $f\in C^\infty(M)$,
\[
 \lim_{N\to\infty}
 \frac{\sum_{i=1}^N\int_{\gamma_i} f\,ds_g}
      {\sum_{i=1}^N\ell(\gamma_i)}
 =\int_M f\,da_g.
\]
The quotient on the left is precisely $\Lambda_N(f\circ\pi)$. Since
smooth functions are uniformly dense in $C(M)$, the same limit holds for
every continuous $f$, and so the sequence is equidistributed on the base
in the sense defined above.

Up to now the metric was fixed. From here on we vary it, and the unit
tangent bundle varies with it. In order to compare the geodesic flows of
different metrics we transport them to a common space, the bundle of
oriented rays, by means of the identifications
\[
 \rays M=(TM\setminus0)/\R_{>0},\qquad
 s_g:\rays M\longrightarrow S_gM,\qquad
 s_g(x,[w])=\left(x,\frac{w}{|w|_g}\right).
\]
For $g\in\Met^r(M)$ we put $\Phi_g^t=s_g^{-1}\ph_g^ts_g$. This is a flow
on $\rays M$, conjugate to the geodesic flow of $g$, and we shall speak
freely of its periodic rays, of their periods and of their returns. The
vector field generating $\Phi_g^t$ depends continuously, in the $C^1$
topology, on the metric $g$ in the $C^2$ topology. Indeed, the geodesic
spray involves only the metric and its first derivatives, and the
normalization $s_g$ depends pointwise on the metric. As a consequence,
if a sequence of metrics converges in $C^2$, then the corresponding
flows on $\rays M$, together with their first derivatives in the space
variable, converge uniformly on bounded intervals of time.

We turn to bumpy metrics. For each positive integer $N$, let
$\cB_N\subset\Met^r(M)$ be the set of metrics all of whose returns at
positive times at most $N$ are nondegenerate. We use the same notation
for every $r$. A metric of class $C^r$ is bumpy exactly when it belongs
to $\cB_N$ for every $N$. That bumpy metrics are generic is the bumpy
metric theorem, announced by Abraham \cite{Abraham} and proved by Anosov
\cite{Anosov}, and it holds in $\Met^r(M)$ for every $r$. In the smooth
case, which is the one we need, we include a short proof based on a
recent theorem of Bernard \cite{Bernard} on generic potentials. It has
the additional feature of producing the bumpy metric in the conformal
class of the given one.

\begin{lemma}\label{lem:bumpy}
Each $\cB_N$ is open in $\Met^r(M)$. Smooth bumpy metrics form a
residual subset of $\Met^\infty(M)$.
\end{lemma}

\begin{proof}
We begin with the density of the smooth bumpy metrics in the smooth
topology. Fix a smooth metric $g_*$, and consider on $T^*M$ the
Hamiltonian $H(x,p)=|p|_{g_*}^2-1$, where $|p|_{g_*}$ denotes the dual
norm. Its Hessian in the fibers is positive definite, and so the theorem
of Bernard \cite[Theorem~1]{Bernard} applies. It gives a residual set of
smooth potentials $\psi$ on $M$ for which the zero level of $H+\psi$ is
regular and the transverse returns of the closed orbits on that level
have no root of unity as an eigenvalue.

We translate this into a statement about metrics. The computation that
follows is a form of the Maupertuis principle. We may restrict to the
potentials with $\psi<1$, which form an open neighborhood of the zero
potential. For such a $\psi$, set $g_\psi=(1-\psi)g_*$ and
$G(x,p)=|p|_{g_\psi}^2-1$. Since
$|p|_{g_\psi}^2=(1-\psi)^{-1}|p|_{g_*}^2$, we have
\[
 H+\psi=(1-\psi)G,\qquad X_{H+\psi}|_{G=0}=(1-\psi)X_G|_{G=0}.
\]
So the two Hamiltonians have the same zero level, and on it their vector
fields differ by a positive factor. The two flows therefore have the
same orbits there, and the same return maps on transverse sections. Now,
under the Legendre identification, the flow of $G$ on its zero level is
the unit-speed geodesic flow of $g_\psi$ with time multiplied by two.
Hence the linearized transverse return of a closed geodesic of $g_\psi$
at its least period has no root of unity as an eigenvalue, and so none
of its powers has the eigenvalue one. This means that $g_\psi$ is bumpy.
Since a residual set is dense, $\psi$ can be taken arbitrarily close to
zero in $C^\infty$, and then $g_\psi$ is as close to $g_*$ as we wish.

Next we prove that $\cB_N$ is open, by showing that its complement is
closed under convergence in $C^2$. Let $g_n\to g$ in $C^2$. We first
observe that, for all large $n$, the periods of the periodic orbits of
the flows $\Phi_{g_n}$ are bounded below by a positive constant.
Otherwise we could find periodic rays converging to some ray $z$, with
periods tending to zero. But the vector field of $\Phi_g$ does not
vanish at $z$, so there is a local coordinate near $z$ that increases
strictly along the orbits of every flow close enough to $\Phi_g$. Since
the speeds are bounded, the short orbits in question do not leave this
coordinate neighborhood. This is impossible, because a coordinate cannot
increase strictly along a closed orbit.

Suppose now that $g_n\notin\cB_N$ for all $n$, and choose for each $n$ a
degenerate return of $g_n$, at some time $T_n\in(0,N]$. By compactness
and by the lower bound on the periods, after passing to a subsequence
the initial rays and the times converge, and the limit is a return of
$g$ at some time $T\in(0,N]$. In local trivializations, the maps induced
by the derivatives on the quotients by the flow directions converge, and
therefore the limiting return has the eigenvalue one as well. So
$g\notin\cB_N$. Since convergence in $C^r$ implies convergence in $C^2$,
this proves that $\cB_N$ is open in $\Met^r(M)$ for each $r$.

Finally, in $\Met^\infty(M)$ each $\cB_N$ contains the smooth bumpy
metrics and is therefore dense. The intersection of the $\cB_N$ is
exactly the set of smooth bumpy metrics, which is thus residual.
\end{proof}

A bumpy metric has few short closed geodesics. This will allow us to
find periodic vectors of large least period.

\begin{lemma}\label{lem:long}
For a bumpy metric of class $C^r$ and every $L>0$, there are only
finitely many periodic orbits of least period at most $L$. If
periodic vectors are dense, those of least period greater than $L$
are also dense.
\end{lemma}

\begin{proof}
Let $g$ be the metric, and suppose that it has infinitely many periodic
orbits of least period at most $L$. Choose vectors $z_j$ on pairwise
distinct such orbits, with least periods $T_j\le L$. By compactness, and
by the lower bound on the periods obtained in the proof of
Lemma~\ref{lem:bumpy}, we may pass to a subsequence such that $z_j\to z$
and $T_j\to T\in(0,L]$. Then $\ph_g^T z=z$, so $z$ is periodic.

We look at the flow near the orbit of $z$ through a section. Take a
small disk through $z$ transverse to the flow. Flowing for times that
tend to zero, we may assume that the $z_j$ lie on this disk. By
transversality, every point of the disk close enough to $z$ has a unique
time close to $T$ at which its orbit hits the disk again, and this
defines a local return map $R_T$ with $R_T(z)=z$. Since $T_j\to T$, the
points $z_j$ are fixed by $R_T$ for all large $j$. Now $T$ is a period
of $z$, possibly a multiple of the least one, and bumpiness says that
$d_zR_T-I$ is invertible in either case. By the inverse function
theorem, $z$ is then an isolated fixed point of $R_T$. This contradicts
the fact that the fixed points $z_j$ lie on distinct orbits and
accumulate at $z$.

The second assertion follows at once. A finite union of periodic orbits
is a closed set with empty interior. So if we remove the periodic orbits
of least period at most $L$ from a nonempty open set, what remains is
still open and nonempty, and it contains a periodic vector as soon as
the periodic vectors are dense.
\end{proof}

The last ingredient is elementary. We shall use it to move a periodic
vector to a prescribed position.

\begin{lemma}\label{lem:move}
Suppose $(x_j,v_j)\to(x,v)$ in $TM$ with $v\ne0$, and fix a neighborhood
of $x$. For all sufficiently large $j$ there are smooth diffeomorphisms
$F_j$ of $M$, equal to the identity outside this neighborhood, such that
$F_j(x)=x_j$ and $d_xF_j v=v_j$. Moreover $F_j\to\id$ in $C^\infty$.
\end{lemma}

\begin{proof}
We work in a coordinate chart centered at $x$, so that $x=0$, and we
choose a ball around the origin contained in the given neighborhood. Let
$\chi$ be a smooth cutoff function supported in this ball and equal to
one near the origin, and let $\lambda$ be a linear functional with
$\lambda(v)=1$. For large $j$ the point $x_j$ lies in the chart, and in
the coordinates we put
\[
 F_j(y)=y+e_j(y),\qquad
 e_j(y)=\chi(y)\big(x_j+\lambda(y)(v_j-v)\big).
\]
The first term of $e_j$ translates the origin to $x_j$, and the second
one corrects the derivative in the direction of $v$. Indeed, since
$\chi=1$ near the origin, we have $F_j(0)=x_j$ and
$d_0F_j(w)=w+\lambda(w)(v_j-v)$, so that $d_0F_j(v)=v_j$.

It remains to see that $F_j$ is a diffeomorphism when $j$ is large.
Extend $e_j$ by zero to all of $\R^2$. Since $x_j\to0$ and $v_j\to v$,
it tends to zero in every smooth norm, and in particular
$\|De_j\|_\infty<1$ for large $j$. Then, for every $y$, the equation
$q=y-e_j(q)$ has a unique solution $q$ by the contraction principle. So
$\id+e_j$ is a bijection of $\R^2$, and its differential is invertible
everywhere. Hence it is a smooth diffeomorphism. It is the identity
outside the ball, so it defines a diffeomorphism $F_j$ of $M$ with the
required properties, and $F_j\to\id$ in $C^\infty$.
\end{proof}

\begin{proof}[Proof of Theorem~\ref{thm:closing}]
There are three steps. We approximate $g$ by metrics to which the
results above apply, we find for these metrics periodic vectors close to
$(x,v)$, and we move them to $(x,v)$.

For the first step we need smooth bumpy metrics $\bar g_j\to g$ in
$C^r$, each of which has a sequence of closed geodesics equidistributed
on the base. If $r=\infty$, the metrics with these two properties form a
residual subset of the Baire space $\Met^\infty(M)$, namely the
intersection of the residual set of Li and Staffa with that of
Lemma~\ref{lem:bumpy}. In particular they are dense, and we choose the
$\bar g_j$ among them. If $r$ is finite, we first approximate $g$ in
$C^r$ by smooth metrics, and then we choose $\bar g_j$ in the same
residual set, inside smaller and smaller $C^r$ neighborhoods of these
smooth metrics. This is possible because such neighborhoods are open in
the smooth topology as well.

For the second step, let $O_j$ be balls in $\rays M$ shrinking to the
ray $(x,[v])$. By Corollary~\ref{cor:mass} the periodic vectors of $\bar
g_j$ are dense, and by Lemma~\ref{lem:long} so are those of least period
greater than $j$. Hence there is a ray $z_j\in O_j$, periodic for $\bar
g_j$, with least period $T_j>j$. Its unit representative
$(x_j,v_j)=s_{\bar g_j}(z_j)$ converges to $(x,v)$, because $v$ is a
unit vector for $g$ and $\bar g_j\to g$.

For the third step we take the diffeomorphisms $F_j$ given by
Lemma~\ref{lem:move} and put $g_j=F_j^*\bar g_j$. Then
\[
 F_j:(M,g_j)\longrightarrow(M,\bar g_j)
\]
is an isometry whose differential sends $(x,v)$ to $(x_j,v_j)$. An
isometry conjugates the geodesic flows, so it preserves least periods
and conjugates the transverse returns at every period. It follows that
$g_j$ is bumpy, and that $(x,v)$ is a unit vector for $g_j$, periodic
with least period $T_j$.

It remains to check that $g_j\to g$ in $C^r$. Write
\[
 g_j-g=F_j^*(\bar g_j-g)+(F_j^*g-g).
\]
Suppose first that $r$ is finite. The diffeomorphisms $F_j$ are
uniformly bounded in $C^{r+1}$, and so the $C^r$ norm of the first term
is at most a constant times that of $\bar g_j-g$, which tends to zero.
The second term tends to zero in $C^r$ by the chain rule, because
$F_j\to\id$ and the derivatives of $g$ up to order $r$ are uniformly
continuous in a finite atlas. For $r=\infty$ the same argument applies
at each finite order.
\end{proof}

\begin{corollary}\label{cor:simultaneous}
Let $g\in\Met^r(M)$ and let $(x_i,v_i)\in S_gM$, $1\le i\le n$,
have pairwise distinct base points. There are smooth bumpy metrics
$g_j\to g$ in $C^r$ for which the prescribed vectors are simultaneously
unit and periodic on geometrically distinct closed geodesics. If
$T_{i,j}$ denotes the corresponding least period, then
$\min_{1\le i\le n}T_{i,j}\to\infty$.
\end{corollary}

\begin{proof}
We follow the proof of Theorem~\ref{thm:closing}, with the same metrics
$\bar g_j$. Fix a distance on $\rays M$. For each $j$ we choose, one
after the other, periodic rays of $\bar g_j$ at distance less than $1/j$
from the $n$ prescribed rays. We apply Lemma~\ref{lem:long} first with
the threshold $j$ and then, each time, with the least period just
obtained as the new threshold. In this way the least periods satisfy
\[
 j<T_{1,j}<\cdots<T_{n,j}.
\]
Closed geodesics with different least periods are geometrically
distinct, that is, they have different images. To see this, consider two
unit-speed closed geodesics with the same image. We claim that they have
a common tangent line at some point. If not, all their intersections
would be transverse, and so the pairs of parameters at which the two
geodesics meet would be isolated in the product of the two parameter
circles. These pairs form a closed set, which would then be finite by
compactness, and this is impossible when the images coincide. So the two
geodesics are tangent somewhere, and by the uniqueness of geodesics with
given initial conditions they agree up to a shift of time and possibly a
reversal. In particular they have the same least period.

Finally we choose pairwise disjoint coordinate balls around the points
$x_i$, which is possible because these points are distinct, and we apply
Lemma~\ref{lem:move} in each ball to the unit representative of the
corresponding periodic ray. The diffeomorphisms so obtained have
disjoint supports. Their composition tends to the identity in $C^\infty$
and has all the prescribed values and derivatives, and the pullback of
$\bar g_j$ by it is the metric $g_j$ we are looking for. The convergence
$g_j\to g$ is proved as before.

Let us note that, here and in Theorem~\ref{thm:closing}, the metrics
$g_j$ themselves have dense periodic vectors. This is true for $\bar
g_j$, and it is preserved by isometries.
\end{proof}

\begin{proof}[Proof of Theorem~\ref{thm:density}]
This is a Baire category argument, in which Theorem~\ref{thm:closing}
provides the density. Fix $r$, and fix a countable basis $(O_n)_{n\ge1}$
of the topology of $\rays M$ consisting of nonempty open sets. For each
$n$, let $\cV_n$ be the set of metrics in $\Met^r(M)$ that have a
nondegenerate periodic orbit meeting $O_n$. Here nondegeneracy is tested
at the least period.

The set $\cV_n$ is dense. Indeed, given $g\in\Met^r(M)$, pick a ray in
$O_n$ and apply Theorem~\ref{thm:closing} to its unit representative for
$g$. The bumpy metrics so obtained converge to $g$ in $C^r$, and each of
them belongs to $\cV_n$: the chosen ray lies on one of its periodic
orbits, and this orbit is nondegenerate because the metric is bumpy.

The set $\cV_n$ is also open, because nondegenerate periodic orbits
persist under perturbation. In more detail, let $g\in\cV_n$, take a
point $z$ of $O_n$ on a nondegenerate periodic orbit of $g$, and a small
disk through $z$, transverse to the flow and contained in $O_n$. Let $R$
be the return map of $g$ to this disk near the given period, so that
$R(z)=z$ and $d_zR-I$ is invertible. Consider now a sequence of metrics
converging to $g$ in $C^r$. They converge in $C^2$, and so, as we saw
before Lemma~\ref{lem:bumpy}, their geodesic flows on the ray bundle
converge in $C^1$ on bounded intervals of time. By transversality, the
corresponding local return maps are defined on a fixed smaller disk, and
they converge to $R$ in $C^1$ there. Now every map close enough to $R$
in $C^1$ has a fixed point near $z$ at which its derivative does not
have the eigenvalue one. So the metrics of the sequence eventually have
a periodic orbit that meets $O_n$ and whose return at the corresponding
period is nondegenerate. Such an orbit is nondegenerate at its least
period too, because an eigenvalue one of the return at the least period
would persist under iteration. Hence they eventually belong to $\cV_n$,
which proves that $\cV_n$ is open.

Next, each $\cB_N$ is open in $\Met^r(M)$ by Lemma~\ref{lem:bumpy}, and
it is dense, either by Theorem~\ref{thm:closing} or directly by the
bumpy metric theorem. The space $\Met^r(M)$ is a Baire space, since it
is an open subset of the Banach space of symmetric two-tensors of class
$C^r$ when $r$ is finite, and of the corresponding Fr\'echet space when
$r=\infty$. Therefore
\[
 \left(\bigcap_{N\ge1}\cB_N\right)\cap\left(\bigcap_{n\ge1}\cV_n\right)
\]
is residual, and in particular dense. A metric in this intersection is
bumpy, and its periodic vectors are dense because some periodic orbit
meets each $O_n$. By Lemma~\ref{lem:long}, for every $L>0$ the periodic
vectors of least period greater than $L$ are dense as well.
\end{proof}

\section*{AI methodology}

This work originated in a suggestion by Federico Rodriguez
Hertz, who pointed out to us that some of the methods developed
in our joint paper with Fei Liu and Yinghan Zhang on the round
two-sphere \cite{LLUZ} might be useful in proving a closing lemma
for geodesic flows. Following his suggestion, we began a series
of exchanges with an AI system that led to a first proof of the
Closing lemma for $C^2$-small perturbations of the metric.

In pursuing the $C^\infty$ closing problem, we turned to the
equidistribution theorems of Li and Staffa \cite{LS} and of
Liu and Liu \cite{LL}. A natural question was what could be
said about the supports of the weak limits of the symmetrized
orbital averages associated with a sequence of closed
geodesics equidistributed on the surface.

Further exchanges with AI systems led to a proof of the
$C^\infty$ closing lemma. It was based on the construction of a
smooth first integral of the geodesic flow on the complement
of the support of such a measure, and on the use of this
first integral to establish the density of periodic vectors
in that complement. In particular, the idea of combining Han's construction
\cite{Han} with the wavefront set estimate of Bohr, Lefeuvre
and Paternain \cite{BLP} to obtain a smooth first integral
outside the support of the measure was suggested by an AI system. The main ideas developed in these
exchanges appear in Sections~\ref{sec:integral}
and~\ref{sec:full}.

The authors then found a much more direct way of bringing it to a close.
They realized that it suffices to establish the full
support property for bumpy metrics
(Theorem~\ref{thm:support}), and that the same first integral
gives it: one produces a single periodic orbit in the complement
of the support and shows that its transverse return
is necessarily degenerate. This is the approach followed
in the present paper.

Throughout this project, our experience of working with
AI systems was very much like having a third co-author.
Their contribution to the development of mathematical
ideas and proofs was substantial, and in our exchanges
with them it often became impossible to tell what was
contributed by the authors and what by the AI. Beyond the exchanges
described above, we used these systems extensively in
drafting and revising the manuscript, checking arguments,
exploring alternative approaches, and searching the
literature for related results and methods.

The authors have independently verified the mathematical
arguments and checked the relevant literature. They take
full responsibility for the originality, correctness,
and integrity of this work, including the accuracy of
its references.

\end{document}